\documentclass[smallextended,envcountsect]{svjour3}
\usepackage[T1]{fontenc}
\usepackage{lmodern}
\usepackage{amsmath,amssymb,graphicx,booktabs,array,microtype}
\usepackage{flafter,placeins}
\usepackage[numbers,sort&compress]{natbib}
\usepackage[hidelinks]{hyperref}
\providecommand{\doi}[1]{\url{https://doi.org/#1}}
\journalname{Preprint}
\renewcommand{\makeheadbox}{}
\title{Reform Timing under Political Stress: Feasibility, Stages and Speed}
\titlerunning{Reform Timing under Political Stress}
\author{Alexander Omelchenko}
\institute{Alexander Omelchenko \at Constructor University Bremen, Bremen, Germany \\
\email{aomelchenko@constructor.university}}
\date{}
\hypersetup{pdftitle={Reform Timing under Political Stress: Feasibility, Stages and Speed},pdfauthor={Alexander Omelchenko}}
\begin{document}
\maketitle

\begin{abstract}
We study minimum-time reform scheduling when implementation and unfinished work generate stress and political mobilisation must remain below a cap during execution and recovery. Without stabilising feedback, we obtain a global regime map for all positive backlog-pressure parameters, workloads, initial stresses and safety margins. In this linear model, at most two instantaneous actions suffice whenever safe completion is possible, although stages beyond two strictly improve optimal completion time when the unrestricted measure optimum spends a positive interval at the cap. Some feasibility-boundary data admit impulses but no finite execution rate; at sufficiently large combined load, completion is feasible exactly when immediate execution is safe. In the full model, every time-optimal finite-action programme with positive completion time reaches its final active mobilisation maximum after completion. Boundary-following schedules and a scalar convex endpoint construction are globally certified against arbitrary measures. In the positive-boundary regime, a safe construction gives an inverse-square upper bound on finite-stage losses, with a coefficient proportional to the cube of the boundary duration. We also obtain an exact feasibility criterion for any prescribed rate cap. Two linear comparisons bound nonlinear completion time and certify safe programmes without assuming weak feedback. Under physical-parameter uncertainty, a conservative construction protects one common schedule, with exact robust optimality when the joint extremal datum is admissible.
\end{abstract}

\keywords{Reform implementation \and Minimum-time control \and State constraints \and Impulse control \and Robust scheduling}
\subclass{49N25 \and 49K15 \and 49J15 \and 91F10}

\section{Introduction}
\label{sec:introduction}

A prescribed reform programme can generate pressure in two ways. Executing it concentrates disruption, whereas leaving it unfinished can prolong the problem it is intended to resolve. If political mobilisation responds with a delay, a pause allows stress to dissipate but leaves a source of further stress in place. We fix the programme's content and seek the earliest safe completion by choosing the dates, sizes and rates of implementation. Safety means that mobilisation must remain below a specified bound both during implementation and throughout subsequent recovery.

For the model without stabilising feedback, we obtain a global minimum-time regime map for unrestricted programmes. If safe completion is possible, at most two instantaneous actions suffice \emph{for feasibility}; additional stages can reduce completion time. Beyond two actions, each additional stage strictly improves the optimum precisely when the unrestricted benchmark, allowing both instantaneous and continuous execution, spends positive time at the mobilisation bound. Some data on the feasibility boundary permit instantaneous actions but no finite execution-rate cap. For sufficiently large combined initial workload and stress, feasibility is equivalent to the safety of immediate completion. Moreover, every optimal finite-impulse programme with positive completion time reaches its final active mobilisation maximum \emph{after} completion. These findings distinguish feasibility, optimal timing, implementation capacity and post-completion monitoring.

Economic analyses of reform timing emphasise political constraints and gradualism~\cite{dewatripont1992,dewatripont1995}, distributional conflict and uncertainty~\cite{alesina1991,fernandez1991}, unemployment and restructuring~\cite{AghionBlanchard1994}, and output contraction and capital accumulation~\cite{CastanheiraRoland2000}. Broader perspectives appear in~\cite{Rodrik1996,Roland2002}, while~\cite{GrassEtAl2008} illustrates the use of dynamic optimisation in social applications. Our mechanism is different: unfinished work continues to generate stress, implementation adds a temporary burden, and mobilisation responds with a lag. We extend the mobilisation mechanism in~\cite{omelchenko-cnsns} and the fixed-load shock-absorption benchmark of~\cite{omelchenko-orf} to the minimum-time completion of a prescribed workload. Neither the desirability of the reform nor the response bound is optimised here.

The mathematical setting is impulsive control with a state constraint. General impulsive systems are treated in~\cite{bressan1991,bressan1994,akp2019,aronna2015}; state-constrained optimality conditions and their qualifications are studied in~\cite{hartl1995,akp2005,bonnans2009,chittaro2025,motta2020,fusco2021}. These theories provide powerful general tools but do not by themselves yield the global regime boundaries of the present scheduling problem. Its additive scalar input admits an explicit jump map, and a nonnegative weighted-response certificate, related to moment duality~\cite{neustadt1964,shapiro2009}, establishes the linear optimum against \emph{all} admissible measure controls.

A finite action budget~\cite{miller1992} and a rate cap represent different implementation capabilities; a related minimum-time comparison appears in~\cite{gajardo2008}. Approximation and impulsive-solution issues are treated in~\cite{wolenski2007,karamzin2015,fusco2024}. Convergence to a safe boundary-touching programme does not imply that its approximants are safe. We therefore construct each finite-stage approximation to satisfy the response bound, including during recovery, and obtain an inverse-square upper bound for its excess completion time, with a coefficient proportional to the cube of the boundary duration.

The linear results hold for every positive backlog-pressure parameter---the ratio of stress due to one unit of unfinished work over a recovery time to stress from executing that unit---and for all workloads, initial stresses and safety margins. They give a complete minimum-time synthesis over nonnegative measures and an exact \emph{feasibility} test for any finite execution-rate cap; the latter is not a full rate-constrained minimum-time synthesis. For stabilising nonlinear feedback, two explicit linear comparisons give safe schedules and lower time bounds without requiring small feedback. Bounds on uncertain physical parameters likewise provide one schedule safe across the specified uncertainty set.

Section~\ref{sec:model} formulates the model, Section~\ref{sec:regime-map} gives the global linear map, Section~\ref{sec:capabilities} compares stages and rate caps, and Section~\ref{sec:guarantees} develops nonlinear and uncertainty guarantees. The appendices establish the global certificates, constructive bounds and limiting cases.

\section{A Model of Reform Implementation and Political Response}
\label{sec:model}

Consider a prescribed reform programme of size $Q>0$, measured in a common unit of implementation. Its content is fixed; the planner chooses how much to execute at each time. The scalar workload aggregates components, so differences between their political constituencies lie outside this timing problem.

Three states describe the timing mechanism. The unfinished workload $B$ measures what remains to be implemented. Accumulated stress $A\geq0$ represents the pressure generated by implementation and by unresolved problems. Mobilisation $S>0$ is a delayed response to that stress. The local voter-flow interpretation in~\cite{omelchenko-orf} motivates it as an intensity of non-mainstream mobilisation near a specified baseline. An application could relate this intensity to a consistently measured support indicator, which requires calibration; the reduced equations do not make $S$ a globally conserved vote share. A specified cap $\bar S$, the response bound of the Introduction, is the largest response the planner is prepared to tolerate. In physical time $\tau$, the model is
\begin{equation}
 \begin{aligned}
 B'&=-u_{\rm phys},\\
 A'&=aB+bu_{\rm phys}-(\rho+\delta S)A,\\
 S'&=S(\alpha A-\gamma-\beta S).
 \end{aligned}
 \label{eq:physical-model}
\end{equation}
Here $a,b,\rho,\alpha,\gamma>0$ and $\delta,\beta\geq0$. The initial conditions are $B(0^-)=Q$, $A(0^-)=A_0\geq0$, and $0<S(0)=S_0\leq\bar S$.

The two stress inputs distinguish postponement from implementation. The term $bu_{\rm phys}$ describes an immediate implementation burden. The term $aB$ applies when delay prolongs a source of pressure that the programme is intended to remove, with that pressure proportional to the unfinished workload. This assumption needs a substantive justification: announcing a reform does not itself make its postponement costly. During a pause the implementation input disappears, but the unfinished-work input remains. Stress dissipates at baseline rate $\rho$. Its effect on mobilisation is measured by $\alpha$, while $\gamma$ is the baseline decay rate of mobilisation. The feedback $\delta SA$ accelerates stress dissipation as mobilisation rises; $\beta S^2$ limits mobilisation growth. The signs and magnitudes of these aggregate responses are assumptions to be assessed for the application.

Once the programme and its cap have been chosen, the planner minimises the time when the whole workload is completed, subject to
\begin{equation}
 S(\tau)\leq\bar S\qquad\hbox{for all }\tau\geq0.
 \label{eq:physical-safety}
\end{equation}
The condition continues after completion, when $B=0$ and execution stops: stress is then decaying, but mobilisation can still rise. Throughout, a safe programme means one satisfying this constraint.

An instantaneous action idealises a reform stage that is short compared with the stress-recovery time. An action of size $p$ reduces $B$ by $p$ and increases $A$ by $bp$, while $S$ remains continuous. To include such actions, replace $u_{\rm phys}\,d\tau$ in the first two equations by a nonnegative Borel measure $d\mu$ on $[0,\infty)$ of total mass $Q$ and compact support. A programme with at most $n$ actions has $\mu=\sum_{j=1}^m p_j\delta_{\tau_j}$, where $m\leq n$. A programme with execution capacity $U_{\rm phys}$ instead has $d\mu=u_{\rm phys}\,d\tau$ with $0\leq u_{\rm phys}\leq U_{\rm phys}$. General measures provide an ideal benchmark which can combine rapid actions with continuous implementation. The two restricted classes describe different capabilities; neither contains the other.

We use the baseline stress-recovery time $1/\rho$ as the time unit and $\Delta_c=\gamma/\alpha$ as the stress unit. The latter is the zero-growth stress level for infinitesimal mobilisation; at the cap this level is $(\gamma+\beta\bar S)/\alpha$. Define
\begin{equation}
 t=\rho\tau,\quad W=\frac{bB}{\Delta_c},\quad y=\frac{A}{\Delta_c},
 \quad x=\frac1g\log\frac{S}{\bar S},\qquad g=\frac{\gamma}{\rho}.
 \label{eq:normalisation}
\end{equation}
The corresponding work measure is $\nu([0,t])=(b/\Delta_c)\mu([0,t/\rho])$. The model becomes
\begin{equation}
 \begin{aligned}
 dW&=-d\nu,\\
 dy&=[\kappa W-(1+d_0e^{gx})y]dt+d\nu,\\
 x'&=y-1-b_0e^{gx},
 \end{aligned}
 \qquad (W,y,x)(0^-)=(w,y_0,-h),
 \label{eq:normalised-model}
\end{equation}
where
\begin{equation}
 \begin{gathered}
 \kappa=\frac{a}{\rho b},\quad d_0=\frac{\delta\bar S}{\rho},
 \quad b_0=\frac{\beta\bar S}{\gamma},\quad
 w=\frac{bQ}{\Delta_c},\quad y_0=\frac{A_0}{\Delta_c},\\
 h=\frac1g\log\frac{\bar S}{S_0},\qquad
 U=\frac{bU_{\rm phys}}{\rho\Delta_c}.
 \end{gathered}
 \label{eq:dimensionless-data}
\end{equation}
Thus safety is $x\leq0$, and the initial response relative to the cap is $S_0/\bar S=e^{-gh}$. The ratio $\kappa=(a/\rho)/b$ compares the stress generated by leaving one unit unfinished for one recovery time with the stress from executing it immediately. It measures relative stress pressure; no monetary or welfare cost is being assigned.

Let $\mathcal M$ denote all nonnegative Borel measures on $[0,\infty)$ with compact support and mass $w$, and define
\begin{equation}
 \begin{aligned}
 \mathcal M_{\mathrm{imp},n}
 &=\left\{\nu\in\mathcal M:\nu=\sum_{j=1}^m q_j\delta_{t_j},\ m\leq n\right\},\\
 \mathcal M_{\mathrm{rate},U}
 &=\{\nu\in\mathcal M:d\nu=u\,dt,\ 0\leq u\leq U\text{ a.e.}\}.
 \end{aligned}
 \label{eq:classes}
\end{equation}
Atoms have positive masses and increasing nonnegative times. For any of these classes $\mathcal C$, write
\begin{equation}
 T^*_{\mathcal C}=\inf_{\nu\in\mathcal C}
 \{T(\nu):x_\nu(t)\leq0\text{ for all }t\geq0\},
 \qquad T(\nu)=\max\operatorname{supp}\nu,
 \label{eq:problem}
\end{equation}
with value $+\infty$ when no safe schedule exists. Since $w>0$, the support is nonempty and compact, so $T(\nu)$ is well defined, and completion means $\nu([0,T])=w$, with $W(t)=0$ exactly for $t\geq T(\nu)$. The physical completion time is $T/\rho$. An immediate full action has $T=0$, whereas every rate-limited schedule satisfies $T\geq w/U$. All three problems include exactly the same recovery constraint.

The measure enters only additively, with constant jump coefficients; no product of a discontinuous state and the control measure is needed. Workload and stress are right-continuous; an atom of mass $q$ sends $(W,y,x)$ to $(W-q,y+q,x)$. The backlog $W(t)=w-\nu([0,t])$ is fixed by the control, while the sum $W+y$ is continuous across atoms and satisfies $(W+y)'=\kappa W-(1+d_0e^{gx})y$ almost everywhere. With $W$ known and bounded measurable, the integral equations for $(W+y,x)$ are locally Lipschitz in their continuous state variables and define a unique solution; then $y$ follows by subtracting $W$. Positivity gives $0\leq W\leq w$ and $0\leq y\leq y_0+(1+\kappa)w$; these bounds prevent finite-time escape.

A \emph{contact} is a time with $x=0$; a (local) maximum is \emph{active} if it reaches the cap. A boundary interval means an interval with $x=0$; a free interval means one with no implementation. Recovery means the entire evolution after completion, including any initial rise in mobilisation.

Safety can be checked over a finite recovery horizon. For $t\geq T$ no work remains; variation of constants gives $y(T)>0$ because $w>0$. Here $y(T)$ includes any final action. Then $y(t)\leq y(T)e^{-(t-T)}$ and
\begin{equation}
 x''=-(1+d_0e^{gx})y-gb_0e^{gx}x'.
 \label{eq:recovery-turning}
\end{equation}
At every zero of $x'$ during recovery, we have $x''=-(1+d_0e^{gx})y<0$, so $x'$ can cross zero only from positive to negative. Hence recovery either decreases immediately or first rises to one strict maximum and then decreases. Because $b_0e^{gx}\geq0$, we have $x'\leq y-1$, so that maximum occurs no later than $T+\log\max\{1,y(T)\}$. After completion, once $y\leq1$ and $x\leq0$ the rest of recovery is safe. Safety at completion alone is not sufficient: $x(T)\leq0$ does not exclude a later violation.

\begin{proposition}[The final active peak follows completion]
\label{prop:final-peak}
Let $\nu$ be time-optimal for~\eqref{eq:normalised-model} in $\mathcal M_{\mathrm{imp},n}$, with $n\geq1$ and $T=T(\nu)>0$. Then the response reaches the cap during recovery, at a unique maximum attained strictly after $T$. Earlier contacts with the cap may also occur.
\end{proposition}
\begin{proof}
The final atom has positive mass $q$. Suppose first that $x(T)=0$. Since $x\leq0$ on both sides of $T>0$, the one-sided derivatives satisfy $x'(T^-)\geq0\geq x'(T^+)$; but the atom raises $y$, and hence $x'$, by $q>0$. Thus $x(T)<0$.

Suppose next that recovery never reaches the cap. As $y(t)\to0$, eventually $x'\leq y-1<-1/2$, and the continuous recovery path therefore has a maximum on $[T,\infty)$. Because it never contacts the cap, that maximum is strictly negative. Move the last atom slightly earlier, keeping it after the preceding one. The trajectory before the new action time is unchanged, and $x<0$ on a neighbourhood of $T$. Continuous dependence of the free flows and the jump map preserves strict safety on any bounded horizon; beyond a sufficiently late time $y<1$ for all such perturbations, so $x'\leq y-1<0$. The modified programme would be safe, use the same number of actions and finish earlier, contradicting optimality. Recovery therefore reaches the cap, at a time after $T$ because $x(T)<0$, and \eqref{eq:recovery-turning} makes this maximum strict and unique.
\end{proof}
The argument uses the isolated final atom of a finite-impulse programme. A general rate-limited optimum need not have the same terminal geometry.

\section{A Global Map of Feasibility and Optimal Timing}
\label{sec:regime-map}

Removing the stabilising feedback yields an exactly solvable model
that will also serve as the conservative comparison system later:
\begin{equation}
 \begin{gathered}
 dW=-d\nu,\qquad dy=(\kappa W-y)\,dt+d\nu,\qquad x'=y-1,\\
 (W,y,x)(0^-)=(w,y_0,-h).
 \end{gathered}
 \label{eq:linear-system}
\end{equation}
Here $\kappa,w>0$, $y_0,h\geq0$, and $T_*=T^*_{\mathcal M}$ denotes
the optimal time over all measures. We test feasibility first, then
distinguish immediate completion, at most two actions, and a positive
boundary interval. Table~\ref{tab:regimes} summarises the tests and
schedules. Set
\begin{equation}
 Z=w+y_0,\qquad q_\kappa=1+1/\kappa,\qquad \sigma=Z-q_\kappa.
 \label{eq:map-coordinates}
\end{equation}
The combined load $Z$ is the stress immediately after executing the
whole programme at zero. The offset $\sigma$ is measured from the
zero-margin feasibility balance $q_\kappa$, not from the threshold for
safe immediate completion.

Executing one unit at zero instead of leaving it unfinished changes the response by
\begin{equation}
 f_\kappa(t)=(1+\kappa)(1-e^{-t})-\kappa t,\qquad
 L_\kappa=\log q_\kappa.
 \label{eq:kernel}
\end{equation}
The transient implementation stress raises the response initially, while
removing unfinished work lowers it later. The strictly concave kernel
therefore has one positive zero $\xi_\kappa>L_\kappa$.
Set $C_\kappa=1-e^{-\xi_\kappa}=\kappa\xi_\kappa/(1+\kappa)$.
For an arbitrary programme,
\begin{equation}
 \begin{split}
 x_\nu(t)&=-h+G_0(t)+\int\widehat f_\kappa(t-s)\,\nu(ds),\\
 G_0(t)&=(\kappa w-1)t+(y_0-\kappa w)(1-e^{-t}),
 \end{split}
 \label{eq:linear-response}
\end{equation}
where the hat denotes zero extension to negative arguments.

Two thresholds answer different questions. Immediate completion requires
room for the subsequent recovery peak, whose height above the initial
response is
\[
 E_+(v)=
 \begin{cases}
 0,&0\leq v\leq1,\\
 v-1-\log v,&v>1.
 \end{cases}
\]
Thus doing everything at zero is safe exactly when $h\geq E_+(Z)$.
The exact threshold for any safe finite completion is
\begin{equation}
 H_\kappa(w,y_0)=
 \begin{cases}
 \displaystyle\max_{0\leq t\leq\xi_\kappa}G_0(t),
       & Z<e^{\xi_\kappa},\\
 E_+(Z),&Z\geq e^{\xi_\kappa}.
 \end{cases}
 \label{eq:feasibility-threshold}
\end{equation}
This maximum is explicit. Its candidates are $0,C_\kappa\sigma$ and,
only when $y_0>1$, $\kappa w<1$ and
$a_0=\log[(y_0-\kappa w)/(1-\kappa w)]\in(0,\xi_\kappa)$,
the value $y_0-1-(1-\kappa w)a_0$.
In particular, for $0\leq y_0\leq1$ the feasibility rule is
\begin{equation}
 \begin{array}{c|c}
 \text{Combined load}&\text{Safe finite completion}\\ \hline
 Z<q_\kappa &h\geq0\\
 Z=q_\kappa &h>0\\
 q_\kappa<Z<e^{\xi_\kappa}&h\geq C_\kappa(Z-q_\kappa)\\
 Z\geq e^{\xi_\kappa}&h\geq Z-1-\log Z .
 \end{array}
 \label{eq:low-stress-feasibility}
\end{equation}
Thus the straight feasibility boundary has a finite range. At large
loads it joins the immediate-action curve tangentially. Equality on its
positive straight part is feasible; the isolated critical point
$Z=q_\kappa,h=0$ is not.

\begin{figure}[!htbp]
\centering
\includegraphics[width=\linewidth]{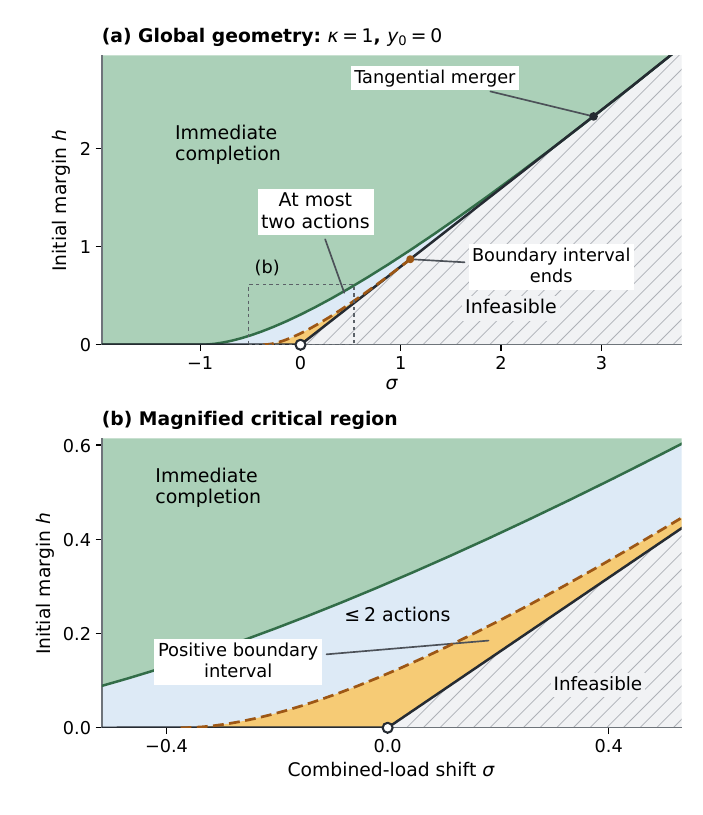}
\caption{Analytic regime map at $\kappa=1$, $y_0=0$. The full view
shows where the feasibility boundary joins the immediate-action curve
at $Z=e^{\xi_\kappa}$; the enlargement shows the positive-boundary
regime. The straight boundary is included except at its origin and
ends at the merger. The dashed saturation curve belongs to the
at-most-two-action region (possibly one delayed action). Both panels
use unscaled workload--margin coordinates.}
\label{fig:full-map}
\end{figure}

Once feasibility is settled, the scheduling question is how much work
to perform at the cap and when to leave it. At a positive-time safe
contact an atom would raise $x'$ at a local maximum and is therefore
impossible. Thus $x'=y-1=0$ and $y=1$. Write the remaining workload as
$W=1/\kappa-D$, with reserve $D>0$ below the critical workload
$1/\kappa$. Along a boundary interval $y\equiv1$, so the stress equation
forces $d\nu=\kappa D\,dt$. Hence $D'=-W'=\kappa D$: the reserve grows
along the cap. To leave it, pause for $r$ and then
execute the remaining mass $1/\kappa-D$. During the pause the response is
$-\kappa D\mathcal A(r)$, where $\mathcal A(r)=r-1+e^{-r}$.
The final stress is
$Y=q_\kappa-D(1+\kappa-\kappa e^{-r})$.
The unique safe exit with an active recovery maximum satisfies
$-\kappa D\mathcal A(r)+E_+(Y)=0$; denote its wait by $r(D)$.
There is a unique stationary departure reserve $D_\kappa$, determined
with $r_\kappa=r(D_\kappa)$ and $y_\kappa>1$ by
\begin{equation}
 \begin{gathered}
 y_\kappa=q_\kappa-D_\kappa(1+\kappa-\kappa e^{-r_\kappa})
       =\frac{(1+\kappa)(1-e^{-r_\kappa})}{\kappa r_\kappa},\\
 -\kappa D_\kappa\mathcal A(r_\kappa)+y_\kappa-1-\log y_\kappa=0,
 \qquad 0<r_\kappa<\xi_\kappa,\quad 0<D_\kappa<1/\kappa.
 \end{gathered}
 \label{eq:exit}
\end{equation}
These constants depend only on $\kappa$. The role of $D_\kappa$ is to
balance time spent working at the cap against the final waiting time.
Starting with a smaller reserve, it is optimal to increase it by
boundary work until $D_\kappa$ is reached. Starting with a larger
reserve, that boundary interval is unnecessary.

An action at zero followed by a free wait to a tangential contact is
specified by the contact time $a$, reserve $D_a$ and initial mass $q_a$.
Here $a$ is a time, distinct from the physical coefficient in
\eqref{eq:physical-model}. The contact equations are
\begin{equation}
 \begin{gathered}
 \sigma=D_a[\kappa e^a-(\kappa+1)],\qquad
 h=\kappa D_a(e^a-1-a),\\
 0\leq a\leq\xi_\kappa,\qquad 0<D_a<1/\kappa,\qquad
 q_a=w-1/\kappa+D_a\geq0.
 \end{gathered}
 \label{eq:entry}
\end{equation}
For each feasible non-immediate datum, these equations give a unique
admissible pair, even when $q_a=0$. To find it using the reserve $D$
rather than the time $a$, eliminate $a$:
$a(D)=\log[(\sigma+(\kappa+1)D)/(\kappa D)]$ and
$H_\sigma(D)=\sigma+D-\kappa D a(D)$. The reserve $D_a$ solves
$H_\sigma(D_a)=h$; the mass constraint $q_a\geq0$ sets its lower bound:
\[
 D_{\min}=\max\{D_{\rm base},1/\kappa-w\},\qquad
 D_{\rm base}=
 \begin{cases}
 -\sigma,&\sigma<0,\\
 0,&\sigma=0,\\
 \sigma/[\kappa e^{\xi_\kappa}-(\kappa+1)],&\sigma>0.
 \end{cases}
\]
The branch ends at $D=1/\kappa$; $H_\sigma'(D)=f_\kappa(a(D))>0$
in the interior, proving uniqueness. The singular endpoint $\sigma=h=0$
is infeasible. The coordinates give the optimal entry only in the
positive-boundary regime. Otherwise they specify a feasible competitor;
the optimum may have no early contact and is determined below.

\begin{table}[!htbp]
\centering
\caption{The four linear measure regimes. Apply the feasibility test
first; $D_a$ is used only for feasible non-immediate data.
Here $Z=w+y_0$, $H=H_\kappa(w,y_0)$ and
$L_b=\kappa^{-1}\log(D_\kappa/D_a)$.}
\label{tab:regimes}
\small
\renewcommand{\arraystretch}{1.13}
\begin{tabular}{@{}p{0.20\linewidth}p{0.28\linewidth}p{0.43\linewidth}@{}}
\toprule
Regime & Test & Optimal programme and time\\
\midrule
Infeasible &
$h<H$, or $Z=q_\kappa,\ h=0$ &
No safe finite programme; $T_*=+\infty$.\\
Immediate &
$h\geq E_+(Z)$ &
One action of mass $w$ at zero; $T_*=0$.\\
At most two actions &
$H\leq h<E_+(Z)$ and $D_a\geq D_\kappa$ &
Endpoint actions, possibly only one delayed action at $T_*>0$.
The least feasible $T$ is given by~\eqref{eq:endpoint-scalar}.\\
Positive boundary interval &
$H\leq h<E_+(Z)$ and $D_a<D_\kappa$ &
Possible initial action, free entry, boundary work, free wait, final action.
$T_*=a+L_b+r_\kappa$.\\
\bottomrule
\end{tabular}
\end{table}

\begin{theorem}[Global linear regime map]
\label{thm:linear-map}
For every $\kappa,w>0$ and $y_0,h\geq0$, the following classification
holds in the measure class.

(i) Safe finite completion exists exactly when
$h\geq H_\kappa(w,y_0)$, except at $Z=q_\kappa,h=0$.
Every feasible datum admits a programme with at most two actions.

(ii) If $h\geq E_+(Z)$, the unique optimum is the immediate action
$w\delta_0$, with completion time zero.

(iii) For feasible data with $h<E_+(Z)$, take \eqref{eq:entry}.
If $D_a<D_\kappa$, the unique
optimum is
\begin{equation}
 \begin{gathered}
 \nu_*=q_a\delta_0+
  \kappa D_a e^{\kappa(t-a)}\mathbf1_{(a,t_b)}(t)\,dt
  +(1/\kappa-D_\kappa)\delta_{T_*},\\
 L_b=\frac1\kappa\log\frac{D_\kappa}{D_a},\qquad
 t_b=a+L_b,\qquad T_*=a+L_b+r_\kappa .
 \end{gathered}
 \label{eq:boundary-programme}
\end{equation}
A zero initial mass is omitted. The last response maximum is at
$T_*+\log y_\kappa>T_*$.

(iv) For the same feasible data, if $D_a\geq D_\kappa$, the unique
optimum has at most two actions,
at zero and completion, and is given by the scalar problem
\eqref{eq:endpoint-scalar} below. It includes a single delayed action
when the optimal initial mass is zero.
\end{theorem}

The feasibility proof and certificates in Appendix~\ref{app:global} compare these programmes with
arbitrary measures, including programmes that begin after zero.
Consequently the classification is global in both workload and initial
state, as well as over competing controls.

\begin{figure}[!htbp]
\centering
\includegraphics[width=\linewidth]{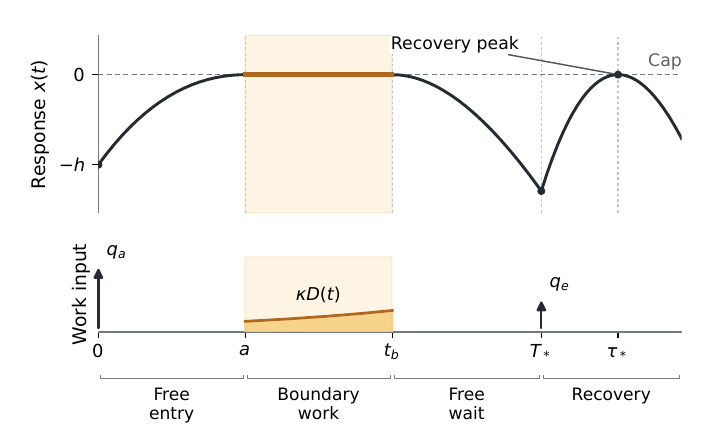}
\caption{Positive-boundary optimum. The response reaches the cap at
$a$, follows it until $t_b$, and returns at the recovery maximum
$\tau_*=T_*+\log y_\kappa>T_*$. The lower panel shows the two atom
masses $q_a,q_e$ and boundary density $\kappa D(t)$. Arrows and
density have no common quantitative vertical scale.}
\label{fig:programme-geometry}
\end{figure}

Figure~\ref{fig:programme-geometry} shows how implementation and the
response cap fit together. An atom changes the slope of $x$,
not its value. The final atom therefore occurs below the cap; the
active recovery maximum is reached only afterwards.

The saturation curve is obtained by setting $D_a=D_\kappa$:
\begin{equation}
 \begin{gathered}
 h_s(\sigma)=\sigma+D_\kappa-
 \kappa D_\kappa\log\frac{\sigma+(\kappa+1)D_\kappa}{\kappa D_\kappa},\\
 -D_\kappa\leq\sigma\leq
 \sigma_+:=D_\kappa[\kappa e^{\xi_\kappa}-(\kappa+1)] .
 \end{gathered}
 \label{eq:saturation}
\end{equation}
Within the feasible set, a positive boundary interval occurs precisely
when $-D_\kappa<\sigma<\sigma_+$ and $h<h_s(\sigma)$.
The curve starts at zero margin and ends tangentially on the positive
straight feasibility boundary. It does not extend to all workloads.
For larger $\sigma$, every feasible non-immediate optimum uses at most
two actions.

For the at-most-two-action regime, let $R$ be the final mass at
time $T$; the initial mass is $w-R$, with $0\leq R\leq w$. Before the
final action, the response equals $-h+F_R(t)$, and the stress just after
it is $v$, where
\[
 F_R(t)=(\kappa R-1)t+[Z-(\kappa+1)R](1-e^{-t}),\qquad
 v=(\kappa+1)R(1-e^{-T})+Ze^{-T}.
\]
Both the implementation interval and the subsequent recovery must be
safe. The smallest required margin for these two endpoint actions is
\[
 J_Z(R,T)=\max\left\{\max_{0\leq t\leq T}F_R(t),\,
                    F_R(T)+E_+(v)\right\}.
\]
Indeed, between the actions $y(t)=\kappa R+
[Z-(\kappa+1)R]e^{-t}$ is monotone, and $F_R'=y-1$.
Thus its maximum occurs at an endpoint or at a descending crossing
of $y=1$. For fixed $T$, each $F_R(t)$ is affine in $R$, while
$F_R(T)+E_+(v)$ is convex; consequently $J_Z(R,T)$ is convex in $R$.
The exact global value in case (iv) is
\begin{equation}
 T_*=\min\{T\geq0:\min_{0\leq R\leq w}J_Z(R,T)\leq h\}.
 \label{eq:endpoint-scalar}
\end{equation}
Thus, at a proposed completion time, minimise a convex function of
one mass. Then find the first time for which this minimum fits within
the available margin. The contact programme defined by~\eqref{eq:entry}, available for
every feasible datum in this regime, supplies the finite search bound
$0\leq T\leq a+r(D_a)$. No monotonicity of the fixed-final-time
profile is assumed.

The restriction $R\leq w$ has substantive meaning. Replacing the initial
state by zero stress and workload $Z$ is equivalent to replacing $\nu$
by $y_0\delta_0+\nu$ while imposing an initial mass of at least $y_0$.
Dropping that lower bound would allow negative initial work in the
original problem. Hence the complete input is $(\kappa,\sigma,h,y_0)$.
For $0\leq y_0\leq1$ the four regime labels depend only on
$(\kappa,\sigma,h)$, so the colours in the figures also apply to
other initial stresses in that range. On the boundary branch the
time likewise depends on $w,y_0$ through their sum once entry is
admissible. In the two-action regime their split can change the
optimal time even when $y_0\leq1$. For $y_0>1$ it can also change
feasibility through the free peak in~\eqref{eq:feasibility-threshold}.

A small margin alone therefore does not identify a regime: its effect
depends on the workload and initial stress shown by the map.

\section{The Value of Stages and Execution Capacity}
\label{sec:capabilities}

The measure map separates feasibility from the value of extra actions.
One action attains $T_*$ in the immediate region, and at most two attain
it in the endpoint region. In the positive-boundary region two actions
still ensure feasibility but cannot reproduce the measure optimum's
boundary density.

Let $T_n^*=T^*_{\mathcal M_{\mathrm{imp},n}}$ and
$n_0=1+\mathbf1_{\{q_a>0\}}$, with $q_a$ from
\eqref{eq:boundary-programme}. Thus $n_0=2$, except when the
initial atom vanishes and $n_0=1$.

\begin{theorem}[Stage flexibility throughout the boundary regime]
\label{thm:stage-law}
At every feasible datum with $D_a<D_\kappa$, finite-budget optima
are attained for $n\geq2$, use their whole budget, and satisfy
\[
 T_{n+1}^*<T_n^*\quad(n\geq2),\qquad
 T_n^*>T_*,\qquad T_n^*\downarrow T_*.
\]
Also $T_2^*<T_1^*$, allowing $T_1^*=+\infty$.
For each $n>n_0$, the safe contact-chain programme below has completion
time $\overline T_n$ and gives, with $N=n-n_0$,
\begin{equation}
 0<T_n^*-T_*\leq\overline T_n-T_*
 =\frac{\kappa(\kappa+1)L_b^3}{24N^2}
 +O(N^{-4}),\qquad N\longrightarrow\infty.
 \label{eq:stage-bound}
\end{equation}
\end{theorem}

Appendix~\ref{app:capabilities} proves the hierarchy without assuming
a common contact structure for finite-budget optima. The coefficient
is a constructed upper bound, not a matching asymptotic for $T_n^*$.

The construction explains the power and the coefficient. Replace a
boundary reserve increment $D\mapsto De^m$ by a free wait $s_1$,
one action of size $D(e^m-1)$, and a second free wait $s_2$.
It leaves the cap tangentially and returns from below, with contact
equations
\begin{equation}
 \kappa(s_1+e^m s_2)=e^m-1,\qquad
 e^{-s_1}=e^m e^{s_2}-(1+1/\kappa)(e^m-1).
 \label{eq:contact-block}
\end{equation}
For each $m>0$ these equations have a unique positive solution,
giving a safe block when $De^m<1/\kappa$. Its duration
$\ell_\kappa(m)=s_1+s_2$ is independent of the initial reserve, and
\[
 \ell_\kappa(m)=\frac m\kappa+
 \frac{\kappa+1}{24\kappa^2}m^3+O(m^5).
\]
The excursion has depth $O(m^2)$ and width $O(m)$; its cubic
area produces the time excess through the reserve identity
\begin{equation}
 \mathcal R=q_\kappa-W-y-(1+\kappa)x,\qquad
 \mathcal R'=\kappa\mathcal R+\kappa(1+\kappa)x.
 \label{eq:linear-reserve}
\end{equation}
Discounted reserve cannot increase on safe paths and is constant on
the boundary. Divide $\kappa L_b$ into $N=n-n_0\geq1$ equal steps.
The resulting safe programme takes time
\[
 \overline T_n=T_*+
 N\ell_\kappa(\kappa L_b/N)-L_b.
\]
This exact formula gives the sufficient deadline test
$\overline T_n\leq T_{\rm deadline}$. For a permitted excess
$\Delta T$, the leading estimate suggests
$N\approx[\kappa(\kappa+1)L_b^3/(24\Delta T)]^{1/2}$;
the exact formula verifies the chosen budget.

For fixed implementation class and all other normalised data, the
linear optimal time is nonincreasing in $h$ and nondecreasing in
$y_0$, $\kappa$, and $w$: greater initial stress or backlog pressure
raises the response under a fixed control. For $w_1<w_2$, scale a safe
control for $w_2$ by $r=w_1/w_2$. With the same $(\kappa,y_0,h)$,
$W_1=rW_2$ and $y_1=ry_2+(1-r)y_0e^{-t}\leq y_2$ because
$y_2(t)\geq y_0e^{-t}$. The stage and rate restrictions are preserved,
and $x_1\leq x_2$. These are time comparisons under a common cap,
not welfare comparisons of reform contents.

On the balance section $\sigma=0$, entry time is
$L_\kappa$ and $D_a=h/(1-\kappa L_\kappa)$. For two margins within its
positive-boundary regime,
\begin{equation}
 T_*(h_2)-T_*(h_1)=\frac1\kappa\log\frac{h_1}{h_2}.
 \label{eq:margin-law}
\end{equation}
In physical units this is $(b/a)\log(h_1/h_2)$, where $a,b$ are
the coefficients of~\eqref{eq:physical-model}. This law holds on the balance section; elsewhere the entry time
changes according to~\eqref{eq:entry}.

Execution capacity imposes a different restriction. Every rate-limited
programme has $T\geq w/U$, but that volume bound misses the pressure
generated while work remains unfinished. There is an exact general
test obtained from the same kernel. Let
$F_\kappa(t)=(1+\kappa)(t-1+e^{-t})-\kappa t^2/2$, so
$F_\kappa'=f_\kappa$, and define
\begin{equation}
 B_U(t)=
 \begin{cases}
 G_0(t),&0\leq t\leq\xi_\kappa,\\
 G_0(t)+U\{F_\kappa(t)-
 F_\kappa(\max\{\xi_\kappa,t-w/U\})\},&t>\xi_\kappa .
 \end{cases}
 \label{eq:rate-lower-envelope}
\end{equation}
\begin{proposition}[Exact feasibility at a prescribed rate cap]
\label{prop:linear-rate-feasibility}
For every $\kappa,w,U>0$ and $y_0,h\geq0$, safe finite completion
with $0\leq u\leq U$ is possible if and only if
\begin{equation}
 h\geq H_U:=\max_{t\geq0}B_U(t),
 \label{eq:rate-feasibility}
\end{equation}
except at $(w,y_0,h)=(1/\kappa,1,0)$. Equality is included
everywhere else.
\end{proposition}

For necessity, only work older than $\xi_\kappa$ can lower the
response at time $t$. Placing as much of it as early as capacity $U$
allows gives $x(t)\geq-h+B_U(t)$. The minimizing prefix depends on
$t$, so the bound alone does not provide one safe schedule.

Appendix~\ref{app:rate-feasibility} constructs a jointly safe
schedule from a maximizing time: free entry, a full-rate prefix followed
by a wait of length $\xi_\kappa$, or full-rate completion. In the
first two cases the cap is reached with $W<1/\kappa$, from which
$u=\min\{U,1-\kappa W\}$ finishes safely. The proof includes
$H_U=0$ and both envelope joins.

Computing $H_U$ requires only scalar extrema: at most one stationary
time on the free branch; on the middle branch,
\[
 B_U'(t)=\kappa w-1+(1+\kappa)U-\kappa Ut
       +[y_0-\kappa w-(1+\kappa)U]e^{-t}
\]
has at most two zeros because its derivative has at most one.
The final branch has at most one maximum. Check these candidates and
the joins. The threshold is nonincreasing in $U$; this is a feasibility
criterion, not a minimum-time synthesis.

Some exact distinctions follow without solving the full rate problem.
If $0\leq y_0\leq1$, $q_\kappa<Z<e^{\xi_\kappa}$ and
$h=C_\kappa(Z-q_\kappa)$, safety forces a positive initial atom.
Consequently this datum is feasible with two actions and infeasible at
every finite rate cap. The same obstruction occurs at
$Z\geq e^{\xi_\kappa}$, $h=E_+(Z)$, where only immediate full execution
is safe. A rate map must therefore retain boundary distinctions that
are invisible to a count of stages.

At regular interior points of the positive-boundary regime, finite
capacity can approximate the ideal programme. Assume
$0<a<\xi_\kappa$, $q_a>0$ and $D_a<D_\kappa$.
Replace the endpoint atoms by full-rate work and re-solve the entry
contact and final recovery equations, keeping departure reserve
$D_\kappa$. The entry Jacobian is nonzero because
$D_a f_\kappa(a)>0$, and the exit recovery height is strictly
decreasing in its wait. The equations are regular as functions of $1/U$ at zero. For large
$U$ they give a safe five-interval programme with rates
$U,0,\kappa D,0,U$ for sufficiently large $U$, and
\begin{equation}
 0<T_{\mathrm{rate},U}^*-T_*\leq
 \overline T(U)-T_*=O(U^{-1}).
 \label{eq:rate-constructive}
\end{equation}
The strict lower bound follows from attainment by weak compactness
of bounded rates and uniqueness of the measure optimum, which has atoms.
Safety holds throughout: the short work intervals stay below the cap,
the free entry is tangential, boundary work is exact, and the final
recovery maximum is active. The candidate gives an upper bound and
deadline test; global rate-optimal synthesis and a unique equal-time
cap are not established.

\section{Nonlinear Feedback, Deadlines and Uncertain Data}
\label{sec:guarantees}

The nonlinear model raises two questions: can we construct a safe
programme, and how far might its completion time be from optimal?
Linear comparisons answer both questions with explicit bounds. Apply
the same work measure to the nonlinear system and to
\begin{equation}
 \begin{aligned}
 dy_+&=(\kappa W-y_+)\,dt+d\nu,&x_+'&=y_+-1,\\
 dy_-&=[\kappa W-(1+d_0)y_-]\,dt+d\nu,&x_-'&=y_--1-b_0 .
 \end{aligned}
 \label{eq:linear-comparisons}
\end{equation}
Both comparisons start at $(y_0,-h)$. The upper model omits
stabilising feedback, whereas the lower one assigns its largest
possible strength along a safe trajectory ($x\leq0$).
Write $\mathcal F_{\mathcal C}$ for the safe programmes in class
$\mathcal C$, and use subscripts $+$ and $-$ for the two comparisons.

\begin{proposition}[Safe sets and completion-time bounds]
\label{prop:comparison}
For measures, any fixed impulse budget or any fixed rate cap, the safe
sets and optimal values satisfy
\begin{equation}
 \mathcal F_{+,\mathcal C}\subseteq\mathcal F_{\mathcal C}
 \subseteq\mathcal F_{-,\mathcal C},\qquad
 T_{-,\mathcal C}^*\leq T_{\mathcal C}^*\leq T_{+,\mathcal C}^*.
 \label{eq:value-bracket}
\end{equation}
An empty safe set has value $+\infty$.
\end{proposition}
\begin{proof}
Put $E=e^{gx}$. The common work input cancels in the stress differences:
\[
 (y_+-y)'=-(y_+-y)+d_0Ey,\qquad
 (x_+-x)'=(y_+-y)+b_0E.
\]
The integrating-factor formula gives $y_+\geq y$, then $x_+\geq x$.
Along a safe nonlinear path $E\leq1$, and similarly
\[
 (y-y_-)'=-(1+d_0)(y-y_-)+d_0(1-E)y,\qquad
 (x-x_-)'=(y-y_-)+b_0(1-E).
\]
These differences are nonnegative. Hence the safe sets are nested.
The common physical programme completes at the same time in all three
systems; taking infima proves the value inequalities.
\end{proof}

No small-feedback condition enters this argument, but the distance
between the two bounds determines how much it resolves.
Both comparison problems use the general map.
For the lower one, put $\lambda=1+d_0$, $\beta_0=1+b_0$ and transform
\begin{equation}
 \widetilde\kappa=\kappa/\lambda,\quad
 \widetilde w=w/\beta_0,\quad
 \widetilde y_0=y_0/\beta_0,\quad
 \widetilde h=\lambda h/\beta_0,\quad
 \widetilde U=U/(\lambda\beta_0).
 \label{eq:comparison-coordinates}
\end{equation}
The time unit is $\widetilde t=\lambda t$; divide its solved time by
$\lambda$. Action counts are unchanged, and transformed masses are
multiplied by $\beta_0$ on return to the original units.

Consequently the model produces three operational regions. If the upper
linear datum is feasible, its schedule is a certified safe nonlinear
programme. If the lower datum is infeasible, no safe nonlinear programme
exists. Between those tests, the comparisons leave feasibility
undecided. For measures the two margin levels are
\[
 H_+=H_\kappa(w,y_0),\qquad
 H_-=\frac{\beta_0}{\lambda}
 H_{\kappa/\lambda}(w/\beta_0,y_0/\beta_0).
\]
The tests retain the isolated critical exceptions in
Theorem~\ref{thm:linear-map}. Their separation can be read particularly
simply at zero margin.

\begin{corollary}[Width of the zero-margin comparison band]
\label{cor:feedback-band}
Assume $h=0$ and $0\leq y_0\leq1$. For measures and for every impulse
budget $n\geq2$, nonlinear completion is guaranteed if
$Z<q_\kappa$, and impossible if
$Z\geq(1+b_0)[1+(1+d_0)/\kappa]$.
The interval between these tests has width
\begin{equation}
 \Delta Z=b_0+\frac{d_0+b_0+d_0b_0}{\kappa}.
 \label{eq:feedback-bandwidth}
\end{equation}
\end{corollary}
\begin{proof}
Apply~\eqref{eq:low-stress-feasibility} to the two linear models.
At zero margin their critical combined loads are $q_\kappa$ and
$\beta_0q_{\kappa/\lambda}$, respectively. The upper model is
feasible below its threshold and admits a programme with at most two
actions. The lower model is infeasible at its threshold and above.
Subtracting the thresholds gives~\eqref{eq:feedback-bandwidth}.
\end{proof}

At zero margin the conservative linear boundary regime occupies
$q_\kappa-D_\kappa<Z<q_\kappa$ and has width $D_\kappa$.
The ratio $\Delta Z/D_\kappa$ therefore compares the unresolved
nonlinear band with the entire stage-sensitive interval on this slice.
When it is near one, the comparison alone may leave that whole range
unclassified. This is not a fraction of the two-dimensional map:
safe constructions and time bounds remain valid even for a wide band,
and the comparisons do not determine an exact nonlinear contact pattern.

A sharper test can retain a certified amount of feedback along a
particular schedule. Fix $0<\eta<1$ and let $(y_\eta,x_\eta)$
solve the \emph{linear} comparison with coefficients $\eta d_0$ and
$\eta b_0$, the same work measure and initial data:
$dy_\eta=[\kappa W-(1+\eta d_0)y_\eta]dt+d\nu$ and
$x_\eta'=y_\eta-1-\eta b_0$.
For a schedule finishing at $T$, it is sufficient to find
$\bar t\geq T$ such that
\begin{equation}
 x_-(t)\geq\frac{\log\eta}{g},\quad x_\eta(t)\leq0
 \quad(0\leq t\leq\bar t),\qquad y_\eta(\bar t)\leq1.
 \label{eq:frozen-feedback-check}
\end{equation}
All these quantities come from two explicit linear trajectories.
For the proof, temporarily clip the feedback to
$E_c(x)=\min\{1,\max\{\eta,e^{gx}\}\}$.
The comparison argument now applies globally because
$\eta\leq E_c\leq1$; it yields
$x_-\leq x_c\leq x_\eta$ and $y_-\leq y_c\leq y_\eta$.
The inequalities in~\eqref{eq:frozen-feedback-check} keep $x_c$
in the strip where $E_c(x_c)=e^{gx_c}$. Uniqueness therefore
identifies the clipped and original nonlinear paths on
$[0,\bar t]$, including any tangencies at the cap.
After $\bar t\geq T$ there is no further work, and
$y(\bar t)\leq y_\eta(\bar t)\leq1$; hence $y$ decreases
and $x'\leq y-1\leq0$, so recovery remains safe.
Simply freezing feedback at an unverified representative value would
not provide this guarantee.

The comparison bounds also assess a deadline. Let
$\overline T_{\mathcal C}$ be the completion time of a
programme certified safe in the chosen class $\mathcal C$
(by the upper model or the refined test), and let $\underline T$
be a proved lower bound. The lower model's unrestricted measure
optimum always supplies one. Then
\begin{equation}
 \underline T\leq T_{\mathcal C}^*\leq\overline T_{\mathcal C},
 \qquad
 0\leq\frac{\overline T_{\mathcal C}-T_{\mathcal C}^*}{T_{\mathcal C}^*}
 \leq\frac{\overline T_{\mathcal C}-\underline T}{\underline T}
 \quad(\underline T>0).
 \label{eq:deadline-guarantee}
\end{equation}
A deadline below $\underline T$ is impossible. A deadline at least
$\overline T_{\mathcal C}$ is met by the explicit safe programme.
Between them a better programme or a sharper lower bound is needed.
When the lower bound is zero, the additive time bracket still applies;
a relative bound is then uninformative.

The same idea can protect one schedule against uncertain physical
parameters. We keep $Q$, $\bar S$ and the physical work measure
$\mu$ fixed: normalising separately for each parameter scenario
must not change the programme being compared. Let $\Theta$ be a
set of data vectors
$\theta=(a,b,\rho,\alpha,\gamma,\delta,\beta,A_0,S_0)$
satisfying
\begin{equation}
\begin{gathered}
 a\leq a^+,\quad b\leq b^+,\quad \rho\geq\rho^->0,
 \quad\alpha\leq\alpha^+,\quad\gamma\geq\gamma^->0,
 \quad\delta,\beta\geq0,\\
 A_0\leq A_0^+,\qquad 0<S_0\leq S_0^+\leq\bar S.
\end{gathered}
\label{eq:applied-parameter-bounds}
\end{equation}
Write $z=\log(S/\bar S)$. For a common open-loop work measure $\mu$, form the conservative system
\begin{equation}
 dA_c=(a^+B-\rho^-A_c)\,d\tau+b^+\,d\mu,
 \qquad z_c'=\alpha^+A_c-\gamma^-,
 \label{eq:applied-robust-comparator}
\end{equation}
with $A_c(0^-)=A_0^+$ and $z_c(0)=\log(S_0^+/\bar S)$.

\begin{proposition}[One schedule for uncertain data]
\label{prop:applied-robust}
If $z_c\leq0$ for all times, the same physical schedule is safe for every datum in $\Theta$. If $\Theta$ contains the joint extremal datum
\begin{equation}
 \theta_c=(a^+,b^+,\rho^-,\alpha^+,\gamma^-,0,0,A_0^+,S_0^+),
 \label{eq:applied-extremal-datum}
\end{equation}
the robust feasible set is exactly the feasible set of this linear system. The robust minimum completion time therefore equals its linear minimum time, separately for measures, every common impulse budget, and every common physical rate cap.
\end{proposition}
\begin{proof}
The stress difference $\Delta_A=A_c-A$ satisfies
\[
 d\Delta_A=-\rho^-\Delta_A\,d\tau+
 [(a^+-a)B+(\rho-\rho^-)A+\delta SA]d\tau
 +(b^+-b)d\mu.
\]
Its initial value and all forcing terms are nonnegative; the
integrating-factor formula therefore gives $\Delta_A\geq0$,
including at atoms and for singular continuous input. Moreover,
\[
 (z_c-z)'=\alpha^+\Delta_A+(\alpha^+-\alpha)A
 +(\gamma-\gamma^-)+\beta S\geq0.
\]
Thus safety for the conservative system implies safety for every allowed datum. If $\theta_c\in\Theta$, safety at that datum is also necessary. Hence $\bigcap_{\theta\in\Theta}\mathcal F_{\theta,\mathcal C}=\mathcal F_{\theta_c,\mathcal C}$, and the objectives coincide because workload and schedule are common.
\end{proof}

The joint-corner condition is essential: correlated uncertainty or
positive lower bounds on feedback may exclude $\theta_c$.
The conservative safety guarantee then remains valid, but exact robust
optimality does not follow. When $\theta_c\in\Theta$, the robust
problem under each stage or physical rate restriction is exactly the
linear problem at $\theta_c$; Sections~\ref{sec:regime-map} and
\ref{sec:capabilities} apply after normalisation at that datum.
Parameter bounds require evidence from the intended application.

For a proposed nonlinear schedule, first use the upper linear model
to certify safety through recovery, and compare its completion time
with a lower-model time bound. If that certificate is too conservative,
apply the refined test~\eqref{eq:frozen-feedback-check} to the same
schedule. Under physical parameter uncertainty, construct one schedule
from the adverse bounds and check whether $\theta_c$ belongs to the
uncertainty set before claiming exact robust optimality. For a finite
rate cap, apply~\eqref{eq:rate-feasibility} to the two linear
comparisons: failure of the lower model rules out that capacity,
whereas an upper-model feasible schedule certifies safety.

\FloatBarrier

\section{Conclusions}
\label{sec:conclusions}

Stage count and execution rate are not interchangeable implementation capabilities. In the linear model, at most two instantaneous actions suffice whenever safe completion is possible; stages beyond two shorten the optimal completion time precisely when the unrestricted programme follows the mobilisation cap for a positive interval. Some feasibility-boundary data admit impulses but no finite rate cap. Above an explicit combined-load threshold, completion is feasible exactly when immediate execution is safe. More generally, every time-optimal finite-action programme with positive completion time reaches its last active mobilisation maximum after the final action; monitoring must therefore continue through recovery.

The linear regime map is also a tool for nonlinear scheduling. Conservative and optimistic linear comparisons give safe programmes and lower completion-time bounds without assuming weak feedback; they do not classify every nonlinear optimum. Bounds on physical parameters protect one common schedule across an uncertainty set, with exact robust optimality if the joint extremal datum is admissible.

Reform content, the mobilisation cap and the stress proxy remain application inputs. Heterogeneous actions and new shocks require richer modelling. The main open mathematical questions are a matching lower bound for finite-stage losses throughout the positive-boundary regime and a global minimum-time synthesis under arbitrary finite rate caps. The present results already give checkable safety and timing guarantees.

\appendix

\section{Proof of the Linear Regime Map}
\label{app:global}

We prove Theorem~\ref{thm:linear-map} directly from the response
formula~\eqref{eq:linear-response}. The argument first finds the least
margin at which any programme is possible, then determines the entry
and exit from a contact. A weighted-response comparison certifies the
two proposed optimal structures against arbitrary measures. The final part treats the zero-margin and limiting-entry
edges separately, because their initial constraints must not be
replaced by interior stationarity conditions.

Use the notation of Section~\ref{sec:regime-map}, with $E=E_+$ and
$\mathcal A(r)=r-1+e^{-r}$.
Since $\widehat f_\kappa(t-s)\ge0$ for $0\le t\le\xi_\kappa$,
safety requires $h\ge\max_{[0,\xi_\kappa]}G_0$.
If $Z\ge e^{\xi_\kappa}$, set $t=\log Z$.
At $t=\log Z\ge\xi_\kappa$ we have $f_\kappa(t)\le0$.
Concavity and $f_\kappa(0)=0$ give
$\widehat f_\kappa(t-s)\ge f_\kappa(t)$ for all $s\ge0$;
for $s>t$ use the zero extension.
thus every programme has response at least that of immediate completion
at this time, requiring $h\ge E(Z)$.
Immediate completion produces $y(t)=Ze^{-t}$, so its maximum response
is $-h+E(Z)$. It is safe exactly when $h\ge E(Z)$ and uniquely
attains time zero. These observations prove the necessary part of
\eqref{eq:feasibility-threshold}.

It remains to consider $1<Z<e^{\xi_\kappa}$ below the immediate
threshold. We seek an initial action followed by a free segment whose
maximum just touches the cap. Its tangency conditions are
\eqref{eq:entry}; eliminating the contact time $a$ gives
\[
 a(D)=\log\frac{\sigma+(\kappa+1)D}{\kappa D},\qquad
 H_\sigma(D)=\sigma+D-\kappa D a(D),\qquad
 H_\sigma'(D)=f_\kappa(a(D)).
\]
The branch $0\le a\le\xi_\kappa$ starts at
$D_{\rm base}=-\sigma$ if $\sigma<0$, at zero if $\sigma=0$, and at
$\sigma/[\kappa e^{\xi_\kappa}-(\kappa+1)]$ if $\sigma>0$.
The initial mass is nonnegative precisely when $D\ge1/\kappa-w$.
Set $D_{\min}=\max\{D_{\rm base},1/\kappa-w\}$.
At $D_{\rm base}$ the height is zero when $\sigma\le0$ and
$C_\kappa\sigma$ when $\sigma>0$. If the additional lower bound
$1/\kappa-w$ is larger, the initial action vanishes: the uncontrolled
trajectory itself reaches its interior maximum there. These are
exactly the endpoint and interior-maximum candidates for $G_0$.
Thus $H_\sigma(D_{\min})=H_\kappa(w,y_0)$ in
\eqref{eq:feasibility-threshold}, with $H_0(0)=0$ understood by
continuity.
Moreover $H_\sigma(1/\kappa)=E(Z)$, and $H_\sigma$ strictly increases
between these endpoints. Hence every non-immediate feasible datum has
one entry $(a,D_a)$ on this branch, with $q_a=w-1/\kappa+D_a\ge0$.
The exception is $\sigma=h=0$, which gives $D_a=0$.
Indeed, the continuous quantity
$\mathcal R=q_\kappa-W-y-(\kappa+1)x$ starts at zero and satisfies
$\mathcal R'=\kappa\mathcal R+\kappa(\kappa+1)x\le\kappa\mathcal R$
on a safe path. Hence $\mathcal R(t)\le0$ at every time.
At completion, writing $v=y(T)$, safe recovery requires
$x(T)\le-E(v)$, so
\[
 \mathcal R(T)\ge q_\kappa-v+(\kappa+1)E(v)
 \ge(\kappa+1)(1/\kappa-\log q_\kappa)>0,
\]
a contradiction. The constructions below establish sufficiency at
every other admissible datum, including the feasibility boundary.

We next verify the exit equations and the sign needed for globality.
Put $\mathcal B(r)=1+\kappa-\kappa e^{-r}$ and
$Y(D,r)=q_\kappa-D\mathcal B(r)$. For $0<D<1/\kappa$,
\[
 \Phi(D,r)=-\kappa D\mathcal A(r)+E(Y(D,r))
\]
strictly decreases in $r$ from $E(q_\kappa-D)>0$ at $r=0$
to minus infinity: $\mathcal A(r)\to\infty$ while $Y(D,r)$
remains bounded.
The free segment stays below the cap, and $\Phi=0$ makes the
subsequent recovery peak touch it. Hence this entry--wait--final-action
construction is safe and uses at most two actions. The unique root
$r(D)>0$ has $1<Y<q_\kappa$; there $\Phi_D,\Phi_r<0$. Define
\[
 \Xi(D,r)=\frac{(1+\kappa)(1-e^{-r})}{Y(D,r)}-\kappa r,
 \quad V(r)=\frac{(1+\kappa)(1-e^{-r})}{\kappa r},
 \quad D_s(r)=\frac{q_\kappa-V(r)}{\mathcal B(r)}.
\]
On $(0,\xi_\kappa)$, $V$ decreases from $q_\kappa$ to one, and
\[
 D_s'(r)=\frac{q_\kappa}{r^2\mathcal B(r)^2}
 \{1-(1+r)e^{-r}
       +\kappa[(1-e^{-r})^2-r^2e^{-r}]\}>0.
\]
The two positive terms follow from $e^r>1+r$ and $2\sinh(r/2)>r$.
The equation $\Xi=0$ is precisely $D=D_s(r)$. Substitution on this
curve gives $\Phi_r=\kappa D_s\Phi_D$, so
$\frac{d}{dr}\Phi(D_s(r),r)=\Phi_D(D_s'+\kappa D_s)<0$.
Its endpoint signs are $E(q_\kappa)>0$ and
$-\kappa D_s(\xi_\kappa)\mathcal A(\xi_\kappa)<0$.
This proves the unique stationary exit $(D_\kappa,r_\kappa)$
in~\eqref{eq:exit}. The contact curve $D(r)$ strictly decreases,
whereas $D_s(r)$ increases. Consequently, along $\Phi=0$,
\begin{equation}
 \operatorname{sign}\Xi(D,r(D))
   =\operatorname{sign}(D-D_\kappa).
 \label{eq:appendix-exit-sign}
\end{equation}
For $r\ge\xi_\kappa$, the same conclusion follows from
$\Xi<f_\kappa(r)\le0$.

We now have feasible candidates; the remaining question is whether an
arbitrary programme can be faster. The following weighted-response
test, a weak-duality argument~\cite{neustadt1964,shapiro2009}, answers
that question without first assuming a contact pattern.
Let $\Lambda\ge0$ be supported on active times of a safe candidate
$\nu_*$ completing at $T_*$. Define its placement price by
$\pi(s)=\int\widehat f_\kappa(t-s)\Lambda(dt)$.
If $\pi\ge c$ on $[0,T_*]$ and $\pi=c$ on
$\operatorname{supp}\nu_*$, every safe mass-$w$ measure supported
in $[0,T_*]$ satisfies
\begin{equation}
 0\ge\int x_\nu\,d\Lambda
   =\int\pi\,d(\nu-\nu_*)
   =\int(\pi-c)\,d\nu\ge0.
 \label{eq:appendix-weighted-test}
\end{equation}
Only linearity, Fubini's theorem and nonnegativity are used.
Equality restricts the competitor to the minimum-price set and forces
the constraints carrying positive multipliers to be active.
A positive atom cannot occur at a contact $t>0$. Since the response
has a maximum there, its left derivative $y(t^-)-1$ is nonnegative
and its right derivative $y(t^+)-1$ nonpositive. An atom of mass
$p>0$ would increase that derivative by $p$, a contradiction.
A density does not create such a jump.

Suppose first that $D_a<D_\kappa$ and $0\le a<\xi_\kappa$.
The programme~\eqref{eq:boundary-programme} is safe explicitly.
Its entry stress is
$y(t)=1-\kappa D_a+\kappa D_a e^{a-t}$, so the response increases
to zero at $a$; along the boundary, $y=1$ and $\dot D=\kappa D$.
The final free wait has response $-\kappa D_\kappa\mathcal A(s)$;
the last action produces stress $y_\kappa=Y(D_\kappa,r_\kappa)>1$,
and the recovery maximum equals zero by the exit equation.
All masses are nonnegative and sum to $w$. When $q_a=0$, the entry is
simply the uncontrolled trajectory; the formulas do not insert an
artificial action at zero.

Put $t_b=a+\kappa^{-1}\log(D_\kappa/D_a)$,
$\omega=\log y_\kappa$, $\tau=T_*+\omega$,
$\chi=e^{-r_\kappa}/y_\kappa$, and
$I_a=(1-\chi)e^{\kappa(t_b-a)}$. Normalise the recovery multiplier to
one. Requiring a constant price on the boundary interval fixes its
exponential density and the weight at $t_b$; matching the price at
zero and $a$ fixes the remaining weight. This gives
\[
 \begin{gathered}
 m_a=\frac{\kappa(\kappa+1)I_a\mathcal A(a)}{f_\kappa(a)},
 \qquad m_b=\kappa-(\kappa+1)\chi,\\
 \Lambda=m_a\delta_a+m_b\delta_{t_b}
 +\kappa(\kappa+1)(1-\chi)e^{\kappa(t_b-t)}
       \mathbf1_{(a,t_b)}(t)\,dt+\delta_\tau .
 \end{gathered}
\]
At $a=0$, set $m_a=0$ by continuity. All other weights are positive;
stationarity gives $(\kappa+1)\chi=\kappa r_\kappa/(e^{r_\kappa}-1)<\kappa$.
Integration, using
$\int_0^\ell e^{-\kappa t}f_\kappa(t)dt=e^{-\kappa\ell}\mathcal A(\ell)$,
gives $c=f_\kappa(\omega)$ and
\[
 \pi(s)=
 \begin{cases}
 c+m_af_\kappa(a-s)-\kappa(\kappa+1)I_a\mathcal A(a-s),&0\le s\le a,\\
 c,&a\le s\le t_b,\\
 f_\kappa(\tau-s),&t_b\le s\le T_*.
 \end{cases}
\]
The curved pieces are strictly concave and have endpoint value $c$;
the exit equality is exactly $\Xi(D_\kappa,r_\kappa)=0$.
Thus~\eqref{eq:appendix-weighted-test} applies.
For $a>0$, equality allows work before $a$ only at zero, and the
positive weight $m_a$ forces $x(a)=0$. Thus the initial mass is fixed by
$-h+G_0(a)+\nu(\{0\})f_\kappa(a)=0$. This also proves uniqueness
when $q_a=0$: since $f_\kappa(a)>0$, no competing programme may add
initial work. The positive multiplier density forces $x=0$ throughout
$(a,t_b)$, hence $y=1$ and exactly $d\nu=\kappa D\,dt$ there.
At $a=0$, $m_a=0$ and there is no entry segment; the same boundary
identity instead fixes the right stress to one and therefore the
initial mass to $1-y_0$. If $y_0=1$, that mass is zero.
Finally mass balance fixes the positive final atom. These equality
conditions prove uniqueness and exclude earlier completion, including
both ways in which the initial action can disappear.

We next treat $D_a\ge D_\kappa$, initially with $h>0$ and
$a<\xi_\kappa$. We minimise within the endpoint class first, then
certify its minimiser against all measures. Thus completeness of the
endpoint class will be a conclusion of the proof.
An endpoint programme enters at $(a,D_a)$ and uses the free exit
$r(D_a)$, giving a feasible competitor with time $T_a=a+r(D_a)$.
The endpoint minimisation~\eqref{eq:endpoint-scalar}, restricted to
$0\le T\le T_a$, $0\le R\le w$, has a nonempty compact feasible set.
Choose a minimiser $(R,T)$, with initial mass $w-R$ and final mass $R$.
Since $h<E(Z)$, $T,R>0$.
There is strict response slack at the final atom. The recovery maximum
must be active, since otherwise the final action could be advanced.
Its stress $v$ therefore exceeds one. Set $\omega=\log v$,
$\tau=T+\omega$ and denote its height before subtracting $h$ by $G$.
Directly,
\begin{equation}
 \begin{gathered}
 v=(\kappa+1)R(1-e^{-T})+Ze^{-T},\qquad
 G=Z-1-(1-\kappa R)T-\log v,\\
 G_R=\kappa T-\frac{(\kappa+1)(1-e^{-T})}{v}
       =f_\kappa(\omega)-f_\kappa(\tau),\qquad
 G_{RR}=\frac{(\kappa+1)^2(1-e^{-T})^2}{v^2}>0.
 \end{gathered}
 \label{eq:appendix-endpoint-derivatives}
\end{equation}
If no early maximum is active, optimality requires $G_R=0$ when
$R<w$ and the one-sided condition $G_R\le0$ when $R=w$: otherwise varying $R$ lowers the recovery
height while retaining prefix slack, and the final action can be advanced.
Then $\Lambda=\delta_\tau$ suffices. Indeed,
$\pi(s)=f_\kappa(\tau-s)$ is strictly concave and its endpoint values
satisfy $\pi(0)=\pi(T)$ when both actions are used, or
$\pi(0)\ge\pi(T)$ when only the final action is used. The latter
inequality is essential: a zero initial action is the endpoint
$R=w$ of the admissible mass interval, not an interior stationary
point.

If an early maximum is active at $a'\in(0,T)$, it is the only one:
the precompletion response increment is
$(\kappa R-1)t+[Z-(\kappa+1)R](1-e^{-t})$, whose second derivative
has constant sign. Its height derivative with respect to $R$ is
$-f_\kappa(a')$.
The case $a'>\xi_\kappa$ is impossible at a minimiser:
then $G_R>0$, since the contact exit has $0<\omega<\log q_\kappa$
and $\tau>a'>\xi_\kappa$; decreasing $R$ lowers both active heights.
The case $a'=\xi_\kappa$ belongs to the singular edge treated below.
Otherwise the unique increasing entry branch gives $a'=a$, $D=D_a$.
Its active recovery equation then gives $T-a=r(D_a)$.
For $R<w$, increasing $R$ lowers the early height, so $G_R\ge0$.
If $R=w$ and $G_R<0$, the single recovery multiplier still suffices.
In all remaining cases use
\[
 \Lambda=\varrho\delta_a+\delta_\tau,\qquad
 \varrho=G_R/f_\kappa(a)\ge0.
\]
The endpoint prices coincide, and
$\pi(a)-\pi(T)=\Xi(D_a,r(D_a))\ge0$ by
\eqref{eq:appendix-exit-sign}. Strict concavity on both free pieces
gives $\pi\ge\pi(T)$, so~\eqref{eq:appendix-weighted-test}
certifies global optimality. Equality allows work at $0,T$ and,
only when $D_a=D_\kappa$, possibly at $a$.
In that case $\varrho>0$: stationarity yields
$f_\kappa(\omega)=f_\kappa(r_\kappa+\omega)$, and
$r_\kappa+\omega>L_\kappa$. Strict decrease of $f_\kappa$
past $L_\kappa$ gives
$G_R=f_\kappa(r_\kappa+\omega)
-f_\kappa(a+r_\kappa+\omega)>0$ for $a>0$.
Equality then forces a contact at $a$, where an atom is forbidden.
Hence every equality competitor uses only $0,T$. The active early
contact fixes its masses when $\varrho>0$; otherwise strict convexity
of $G$ and endpoint stationarity do so. The positive final mass
excludes earlier completion.

The zero-margin edge requires a one-sided argument at the initial
state. Below the immediate threshold, feasibility with $h=0$ implies
$1<Z<q_\kappa$ and $y_0\le1$, and the entry formulas reduce to
\[
 a=0,\qquad D_a=q_\kappa-Z=-\sigma,\qquad q_a=1-y_0.
\]
The boundary proof above already covers $D_a<D_\kappa$, including
$y_0=1$, when the programme starts on the boundary without an atom.
For $D_a\ge D_\kappa$, an endpoint programme starts with stress
$Z-R$. Safety at time zero therefore requires
$R\ge Z-1$, in addition to $R\le w$. At $R=Z-1$ the initial
stress is exactly one, the safe completion time is $r(D_a)$, and
$G_R=-\Xi(D_a,r(D_a))\le0$. If this inequality is strict and
$R<w$, increasing $R$ makes the initial derivative inward and lowers
the recovery peak, permitting an earlier completion. Hence a minimiser
at this lower mass endpoint can occur only when $G_R=0$, or when it
also equals $w$.

For $R>Z-1$ the initial derivative is strictly inward. The free stress
is monotone, so its response cannot have a positive interior maximum;
the strict slack at the final atom protects the rest of the prefix.
The preceding variation in $R$ now applies: $G_R=0$ at an interior
minimiser and $G_R\le0$ at $R=w$. Every remaining possibility
therefore satisfies the same single-recovery-price certificate.
Strict convexity of $G$ fixes the mass as before. In particular,
$y_0=1$ forces $R=w$ and no initial atom. This proves the claimed
optimum at zero margin without assuming strict initial slack.

The other limiting case is $a=\xi_\kappa$. Here the ordinary entry
weight contains $f_\kappa(a)$ in its denominator, so its formula
cannot be used. Instead, safety itself fixes the entire entry.
Write
\[
 D_f=\frac{\sigma}{\kappa e^{\xi_\kappa}-(\kappa+1)}>0,
 \qquad h=C_\kappa\sigma=H_\kappa(w,y_0).
\]
At $t=\xi_\kappa$ the uncontrolled response is already at the cap.
Since $f_\kappa(\xi_\kappa-s)>0$ for $0<s<\xi_\kappa$, the
response formula and nonnegative control give
\[
 0\ge x_\nu(\xi_\kappa)
   =\int_{(0,\xi_\kappa)}f_\kappa(\xi_\kappa-s)\,\nu(ds)
   \ge0.
\]
Thus every safe competitor has no work in $(0,\xi_\kappa)$ and
satisfies $x(\xi_\kappa)=0$. No atom is possible at this
positive-time contact. The two one-sided derivatives therefore
coincide and vanish, giving $y(\xi_\kappa)=1$. Solving the free
stress equation fixes
$\nu(\{0\})=w-1/\kappa+D_f\ge0$, including equality. All
competitors have the same safe prefix and the same contact state
$(W,y,x)=(1/\kappa-D_f,1,0)$.

It remains to optimise only their common continuation. If
$D_f<D_\kappa$, the boundary certificate already proved applies
with local entry time zero and initial stress one. It gives no initial
atom, boundary motion to $D_\kappa$, and the stationary exit.
If $D_f\ge D_\kappa$, use the single-atom exit with wait $r(D_f)$.
On the remaining interval its price is $f_\kappa(\tau-s)$;
the starting price exceeds the final price by
$\Xi(D_f,r(D_f))\ge0$. Strict concavity makes the final time the
only admissible place for work. When equality also makes the starting
price minimal, an atom there is still forbidden by contact safety.
The continuation is consequently unique in either case. With
$D_e=\max\{D_f,D_\kappa\}$, its exact completion time is
\[
 T_*=\xi_\kappa+\frac1\kappa\log\frac{D_e}{D_f}+r(D_e).
\]
This conditional comparison handles the limiting entry without an
infinite multiplier, and also covers its intersection with saturation.
Finally, $D_a=D_\kappa$ is equivalent to~\eqref{eq:saturation};
the restrictions $0\le a\le\xi_\kappa$ give its stated domain.

\section{Proof of the Stage Hierarchy and Approximation Bound}
\label{app:capabilities}

We prove Theorem~\ref{thm:stage-law} at fixed data with
$0<D_a<D_\kappa<1/\kappa$; zero initial mass and entry times
$a=0$ or $a=\xi_\kappa$ are allowed. Splitting an internal action creates
slack for earlier completion, with a separate first step for endpoint
programmes. Concatenated contact excursions then give the quantitative bound.

For $n\ge2$, the two-action competitor bounds the completion horizon. Ordered action
times and nonnegative masses of sum $w$ form a compact set; the continuous
response kernel and a common recovery horizon make safety closed.
Discarding zero masses and combining coincident times proves attainment of
$T_n^*$ for $n\ge2$. The same argument applies to $T_1^*$ when finite,
using a one-action competitor.
Uniqueness of the measure optimum, whose positive boundary density is
not atomic, gives $T_n^*>T_*$ for every finite feasible budget.

Writing $v=y(T)$, Proposition~\ref{prop:final-peak} gives strict slack at the final atom and
an active recovery maximum at $T+\log v$, with $v>1$.
No positive atom can occur at a positive-time contact, since it raises
the response derivative. These facts identify the safe perturbations below.

Suppose an atomic optimum contains $p\delta_s$ with $0<s<T$.
Replace it by $(p/2)(\delta_{s-d}+\delta_{s+d})$, with $d>0$ small
enough to remain between neighbouring actions. For $t\ge s+d$,
the exact response change is
\begin{equation}
 \widetilde x(t)-x(t)
 =-(1+\kappa)p e^{s-t}(\cosh d-1)<0.
 \label{eq:appendix-split-gain}
\end{equation}
Indeed, the affine part of $f_\kappa$ cancels under the symmetric split.
Before $s-d$ nothing changes, and strict slack around the old atom
protects the split interval: continuity of the zero-extended kernel
gives uniform response convergence there as $d\to0$, although the two
new masses themselves are not small. Thereafter the gain is uniformly positive
on any fixed horizon containing all possible active maxima. A small
advance of the final action is consequently safe and strictly reduces
completion time. The remaining tail is safe once stress falls below
one. This uses one extra action and also covers a first action that
occurs strictly after zero.

It remains to justify the first step of the hierarchy when no internal
atom is present. Minimise time within the endpoint class
$(w-R)\delta_0+R\delta_T$, $0<R\le w$, allowing a zero initial mass.
A minimiser exists by compactness. Use the recovery stress $v$, height
$G$, and mass derivative $G_R$ from
\eqref{eq:appendix-endpoint-derivatives}, with $\omega=\log v$ and
$\tau=T+\omega$.
If the early constraint has strict slack, optimality requires $G_R=0$
for $R<w$ and $G_R\le0$ for $R=w$. Otherwise an admissible mass change
lowers the recovery peak, permitting an earlier final action.
At $h=0$, a strictly inward initial derivative supplies the corresponding
prefix slack; a zero initial derivative is treated as an early contact.
These derivative conditions make the strictly concave price
$\pi(s)=f_\kappa(\tau-s)$ minimal at the used endpoints, with
$\pi(0)\ge\pi(T)$ when only the final action is used.
The weighted-response test~\eqref{eq:appendix-weighted-test} would
therefore exclude every earlier safe completion: strict concavity confines
work to the endpoint minima, and completion before $T$ would require
unsafe immediate execution. This contradicts $T_*<T$. Hence an endpoint
minimiser has an active early contact.

An interior early contact at $a'>\xi_\kappa$ is impossible. Its free
exit has $0<\omega<\log q_\kappa$, whereas $\tau>a'>\xi_\kappa$;
therefore $G_R>0$. The early peak has mass derivative
$-f_\kappa(a')>0$, so decreasing $R$ lowers both peaks, again improving
completion. Thus $0\le a'\le\xi_\kappa$. Uniqueness of the admissible
entry branch identifies this contact with $(a,D_a)$, and the active
recovery equation fixes the remaining wait to $r(D_a)$.
At $a=0$, the post-initial stress equals one; at $a=\xi_\kappa$,
feasibility forces the initial mass and contact state. The same
identification therefore holds on both edges.

The stationary-exit calculation gives
\[
 f_\kappa(\tau-a)-f_\kappa(\tau-T)
   =\Xi(D_a,r(D_a))<0,
\]
because $D_a<D_\kappa$. Choose $s\in(a,T)$ sufficiently close to $a$
that this inequality still holds with $a$ replaced by $s$. Move a small
mass $\epsilon$ from the final action to $s$. The entire trajectory
through the early contact is unchanged. The free segment after that
contact lies strictly below the cap, so the new action is safe for
sufficiently small $\epsilon$. The recovery maximum decreases by
\[
 \epsilon\,[f_\kappa(\tau-s)-f_\kappa(\tau-T)]+O(\epsilon^2)<0.
\]
Its displacement contributes only second-order terms since the old
maximum is strict. The new slack permits an advance of the final
action. This adds one action, including when $q_a=0$, and preserves
any initial mass forced by a feasibility equality.

A two-action optimum with an atom in $(0,T)$ can be improved by
splitting it; otherwise it is an endpoint minimiser, improved by
adding at most one action. Both give $T_3^*<T_2^*$.
A single delayed action cannot optimise under budget two, since its
endpoint improvement would still use at most two actions. Thus
$T_2^*<T_1^*$, also when the latter is infinite.
Inductively, $T_n^*<T_{n-1}^*$ forces every budget-$n$ optimum to use
all $n$ actions. For $n\ge3$ there is an interior atom, so
\eqref{eq:appendix-split-gain} gives $T_{n+1}^*<T_n^*$.

We finally construct the sequence in~\eqref{eq:stage-bound}.
The contact equations~\eqref{eq:contact-block} have a unique positive
solution for every $m>0$. Put $M=e^m$ and eliminate
$s_1=(M-1)/\kappa-M s_2$. On
$0<s_2<(M-1)/(\kappa M)$, the remaining equation is $F(s_2)=0$,
where
\[
 F(s_2)=e^{-(M-1)/\kappa+M s_2}-M e^{s_2}
                    +q_\kappa(M-1),\qquad
 F'(s_2)=M(e^{-s_1}-e^{s_2})<0.
\]
At the left endpoint $F(0)=t-1+e^{-t}>0$ for
$t=(M-1)/\kappa$; at the right $F=M(1+\bar s-e^{\bar s})<0$
for $\bar s=(M-1)/(\kappa M)$. Before the action stress is below
one and the response decreases; after it stress is above one until the
terminal contact, so the response increases back to zero. The whole
block is safe whenever $DM<1/\kappa$.

Rescale $s_2=m\vartheta$. After division by $m^2$, the last equation
has limit $1/(2\kappa^2)-\vartheta/\kappa=0$ and nonzero derivative
in $\vartheta$. The implicit-function theorem gives an analytic short
branch with $s_1,s_2=m/(2\kappa)+O(m^2)$. Its two leading parabolic
response pieces have acceleration $-\kappa D$, giving
\[
 \int_0^{\ell_\kappa(m)}(-x(t))\,dt
       =\frac{Dm^3}{24\kappa^2}+O(m^4).
\]
Integrating~\eqref{eq:linear-reserve} between the contacts yields
\[
 De^{m-\kappa\ell_\kappa(m)}
   =D-\kappa(1+\kappa)
       \int_0^{\ell_\kappa(m)}e^{-\kappa t}(-x(t))\,dt.
\]
Consequently
$\ell_\kappa(m)=m/\kappa+(\kappa+1)m^3/(24\kappa^2)+O(m^4)$.
The contact equations are invariant under
$(m,s_1,s_2)\mapsto(-m,-s_2,-s_1)$: substitute and multiply
the first equation by $-e^m$ and the second by $e^m$.
Uniqueness of the analytic branch gives $s_1(-m)=-s_2(m)$,
so $\ell_\kappa$ is odd and the remainder improves to $O(m^5)$. Negative $m$ is used only for this analytic
identity; the physical construction always has positive increments.

Retain the exact measure programme's entry and stationary exit and
divide $\zeta=\log(D_\kappa/D_a)=\kappa L_b$ into $N$ equal increments.
This is possible for every integer $N\ge1$, since all intermediate
reserves remain between $D_a$ and $D_\kappa<1/\kappa$.
The safe blocks have total mass $D_\kappa-D_a$, so the endpoint masses
remain unchanged. Their number of actions is $N+n_0$, and the exact
excess time is
\[
 N\ell_\kappa(\zeta/N)-\zeta/\kappa
  =\frac{\kappa+1}{24\kappa^2}\frac{\zeta^3}{N^2}+O(N^{-4})
  =\frac{\kappa(\kappa+1)L_b^3}{24N^2}+O(N^{-4}).
\]
This proves~\eqref{eq:stage-bound} and convergence to $T_*$.

\section{Proof of the Finite-Rate Feasibility Criterion}
\label{app:rate-feasibility}

We prove Proposition~\ref{prop:linear-rate-feasibility}. Write $\xi=\xi_\kappa$, $f=f_\kappa$, $F=F_\kappa$ and $\ell=w/U$. The maximum $H_U$ is defined by~\eqref{eq:rate-lower-envelope}--\eqref{eq:rate-feasibility}.
The lower envelope first gives necessity at each time separately.
For sufficiency, a time maximising that envelope selects one safe
prefix. We complete the remaining work from its terminal contact.
The only additional argument is needed when the envelope has maximum
zero and no positive maximising time is immediately available.

For every control,
$x(t)=-h+G_0(t)+\int_0^t f(t-s)u(s)\,ds$.
At a fixed $t\le\xi$, this integral is minimized by postponing all
work. For $t>\xi$, the kernel is negative and increasing as a
function of $s$ on $[0,t-\xi)$, so its minimum is attained by
working at rate $U$ on
$[0,\min\{t-\xi,\ell\}]$ and postponing any remaining work.
Thus $x(t)\ge-h+B_U(t)$, proving necessity.
The function $B_U$ is continuously differentiable and $B_U(0)=0$.
For $t\ge\xi+\ell$, its tail is the response increment after
full-rate completion, hence $B_U(t)=-t+O(1)\to-\infty$.
Its maximum therefore exists and is nonnegative.

First set $h=H_U$; any larger margin only translates the response
downward. We construct a safe programme whenever the maximum is attained
at $t_*>0$; this holds if $H_U>0$, since $B_U(0)=0$.
At any state with $y\le1$, $x\le0$ and $W<1/\kappa$, the rule
$u=\min\{U,1-\kappa W\}$, continued until $W=0$, completes in
finite time while preserving $y\le1$ and thus safety.
Indeed, at $y=1$ the stress derivative $\kappa W-1+u$ is
nonpositive, and the execution rate is at least
$\min\{U,1-\kappa W_{\rm start}\}>0$ until completion.
It remains to reach such a state safely, or to finish all work.

If $t_*\le\xi$, wait until $t_*$. Stationarity gives $y(t_*)=1$,
and
$G_0(t_*)=(1-\kappa w)(e^{t_*}-1-t_*)\ge0$.
Hence $w<1/\kappa$, unless $w=1/\kappa$, $y_0=1$, and $H_U=0$.
The free prefix is safe by the definition of $H_U$; then use the
continuation above.

If $\xi<t_*<\xi+\ell$, work at rate $U$ on $[0,t_{\rm w}]$,
where $t_{\rm w}=t_*-\xi$, then wait for $\xi$.
This attains $B_U(t_*)$, and $f(\xi)=0$ implies $y(t_*)=1$.
Put $c=\kappa(w-Ut_{\rm w})$ and let $y_{\rm w}$ be stress at the
end of work. Then $y_{\rm w}=c+(1-c)e^\xi$.
If $c\ge1$, we would have $y_{\rm w}\le1$ and
$y'(t_{\rm w}^-)=c+U-y_{\rm w}\ge U$.
During full-rate work, $y''+y'=-\kappa U$, so $y'$ would be
positive throughout; during the subsequent wait stress would remain
at most one. Response would then decrease strictly, contradicting
$B_U(t_*)=H_U\ge0$. Thus $c<1$ and $y_{\rm w}>1$.
The wait increases the response to its maximum $H_U$. During work,
$y'$ can change sign only from positive to negative, so the response
has no peak above its endpoint values. The whole prefix is safe,
and $W(t_*)<1/\kappa$ allows the continuation described above.

If $t_*\ge\xi+\ell$, complete all work at rate $U$ on $[0,\ell]$.
Stationarity gives $y(\ell)=e^{t_*-\ell}\ge e^\xi>1$.
The same shape argument protects the work interval; recovery
increases response to $H_U$ at $t_*$ and then decreases it.
This also gives a safe programme. These constructions cover every
$H_U>0$ and every nonexceptional positive-time zero maximum.

For a zero envelope, fix $w,U$ and vary initial stress. Increasing it
by $\Delta\ge0$ adds $\Delta(1-e^{-t})$ to the envelope and to
every fixed-control response. Thus $H_U$ is nondecreasing,
$1$-Lipschitz and unbounded (evaluate at any $0<t<\xi$); safety
at a larger initial stress implies safety at a smaller one.
If $H_U(y_0)=0<h$, choose $\bar y>y_0$ with
$0<H_U(\bar y)\le h$, construct there and reuse the schedule at
$y_0$. If $H_U(y_0)=h=0$, then $y_0\le1$.
For $w<1/\kappa$ the continuation applies immediately; for
$w=1/\kappa$, $y_0<1$, work briefly at full rate to reach
$W<1/\kappa$ while preserving $y<1$.

For $w>1/\kappa$, $H_U(1)>0$, since
$G_0'(0)=0$ and $G_0''(0)=\kappa w-1>0$ at initial stress one.
Let $\bar y\in[y_0,1)$ be the largest stress with $H_U(\bar y)=0$,
and take $y^{(j)}\downarrow\bar y$ with $H_U(y^{(j)})>0$.
Their initial slopes stay strictly negative, so $B_U<0$ on a common
interval $(0,t_0]$; but their positive maxima occur after $t_0$.
Since $B_U(t)=-t+O(1)$ uniformly for bounded initial stresses,
maximising times are also uniformly bounded above. A subsequence
converges to $\bar t>0$ with
$B_U(\bar t;\bar y)=H_U(\bar y)=0$.
Construct there and reuse the schedule at $y_0$.

The exceptional state is infeasible already in the measure class by
Theorem~\ref{thm:linear-map}(i), completing the proof.

\noindent\textbf{Declarations.} \textit{Funding:} None. \textit{Competing interests:} None. \textit{Data and code:} No empirical data. \textit{AI use:} OpenAI ChatGPT was used for language editing, and writing code for numerical verification and figure plotting; the author is solely responsible for all mathematical content, proofs, and conclusions.


\begin{thebibliography}{10}
\providecommand{\url}[1]{{#1}}
\providecommand{\urlprefix}{URL }
\expandafter\ifx\csname urlstyle\endcsname\relax
  \providecommand{\doi}[1]{DOI~\discretionary{}{}{}#1}\else
  \providecommand{\doi}{DOI~\discretionary{}{}{}\begingroup
  \urlstyle{rm}\Url}\fi

\bibitem{AghionBlanchard1994}
Aghion, P., Blanchard, O.J.: On the speed of transition in {Central Europe}.
\newblock NBER Macroeconomics Annual \textbf{9}, 283--320 (1994).
\newblock \doi{10.1086/654255}

\bibitem{alesina1991}
Alesina, A., Drazen, A.: Why are stabilizations delayed?
\newblock Am. Econ. Rev. \textbf{81}(5), 1170--1188 (1991)

\bibitem{aronna2015}
Aronna, M.S., Rampazzo, F.: {$L^1$} limit solutions for control systems.
\newblock J. Differential Equations \textbf{258}(3), 954--979 (2015).
\newblock \doi{10.1016/j.jde.2014.10.013}

\bibitem{akp2005}
Arutyunov, A., Karamzin, D., Pereira, F.: A nondegenerate maximum principle for
  the impulse control problem with state constraints.
\newblock SIAM J. Control Optim. \textbf{43}(5), 1812--1843 (2005).
\newblock \doi{10.1137/S0363012903430068}

\bibitem{akp2019}
Arutyunov, A., Karamzin, D., Pereira, F.L.: Optimal Impulsive Control: The
  Extension Approach, \emph{Lecture Notes in Control and Information Sciences},
  vol. 477.
\newblock Springer (2019).
\newblock \doi{10.1007/978-3-030-02260-0}

\bibitem{bonnans2009}
Bonnans, J.F., Hermant, A.: Second-order analysis for optimal control problems
  with pure state constraints and mixed control-state constraints.
\newblock Ann. Inst. H. Poincar{\'e} C Anal. Non Lin{\'e}aire \textbf{26}(2),
  561--598 (2009).
\newblock \doi{10.1016/j.anihpc.2007.12.002}

\bibitem{bressan1991}
Bressan, A., Rampazzo, F.: Impulsive control systems with commutative vector
  fields.
\newblock J. Optim. Theory Appl. \textbf{71}(1), 67--83 (1991).
\newblock \doi{10.1007/BF00940040}

\bibitem{bressan1994}
Bressan, A., Rampazzo, F.: Impulsive control systems without commutativity
  assumptions.
\newblock J. Optim. Theory Appl. \textbf{81}(3), 435--457 (1994).
\newblock \doi{10.1007/BF02193094}

\bibitem{CastanheiraRoland2000}
Castanheira, M., Roland, G.: The optimal speed of transition: A general
  equilibrium analysis.
\newblock Int. Econ. Rev. \textbf{41}(1), 219--240 (2000).
\newblock \doi{10.1111/1468-2354.00062}

\bibitem{chittaro2025}
Chittaro, F.C., Poggiolini, L.: Optimality conditions for control problems
  under pure state constraints.
\newblock Set-Valued Var. Anal. \textbf{33}, 39 (2025).
\newblock \doi{10.1007/s11228-025-00774-2}

\bibitem{dewatripont1992}
Dewatripont, M., Roland, G.: Economic reform and dynamic political constraints.
\newblock Rev. Econ. Stud. \textbf{59}(4), 703--730 (1992).
\newblock \doi{10.2307/2297994}

\bibitem{dewatripont1995}
Dewatripont, M., Roland, G.: The design of reform packages under uncertainty.
\newblock Am. Econ. Rev. \textbf{85}(5), 1207--1223 (1995)

\bibitem{fernandez1991}
Fern{\'a}ndez, R., Rodrik, D.: Resistance to reform: Status quo bias in the
  presence of individual-specific uncertainty.
\newblock Am. Econ. Rev. \textbf{81}(5), 1146--1155 (1991)

\bibitem{fusco2021}
Fusco, G., Motta, M.: No infimum gap and normality in optimal impulsive control
  under state constraints.
\newblock Set-Valued Var. Anal. \textbf{29}, 519--550 (2021).
\newblock \doi{10.1007/s11228-021-00576-2}

\bibitem{fusco2024}
Fusco, G., Motta, M.: A note on impulsive solutions to nonlinear control
  systems.
\newblock IEEE Control Syst. Lett. \textbf{8}, 832--837 (2024).
\newblock \doi{10.1109/LCSYS.2024.3404328}

\bibitem{gajardo2008}
Gajardo, P., Ram{\'i}rez~C., H., Rapaport, A.: Minimal time sequential batch
  reactors with bounded and impulse controls for one or more species.
\newblock SIAM J. Control Optim. \textbf{47}(6), 2827--2856 (2008).
\newblock \doi{10.1137/070695204}

\bibitem{GrassEtAl2008}
Grass, D., Caulkins, J.P., Feichtinger, G., Tragler, G., Behrens, D.A.: Optimal
  Control of Nonlinear Processes: With Applications in Drugs, Corruption, and
  Terror.
\newblock Springer, Berlin, Heidelberg (2008).
\newblock \doi{10.1007/978-3-540-77647-5}

\bibitem{hartl1995}
Hartl, R.F., Sethi, S.P., Vickson, R.G.: A survey of the maximum principles for
  optimal control problems with state constraints.
\newblock SIAM Rev. \textbf{37}(2), 181--218 (1995).
\newblock \doi{10.1137/1037043}

\bibitem{karamzin2015}
Karamzin, D.Y., de~Oliveira, V.A., Pereira, F.L., Silva, G.N.: On the
  properness of an impulsive control extension of dynamic optimization
  problems.
\newblock ESAIM Control Optim. Calc. Var. \textbf{21}(3), 857--875 (2015).
\newblock \doi{10.1051/cocv/2014053}

\bibitem{miller1992}
Miller, B.M., Rubinovich, E.J.: Optimal impulse control problem with
  constrained number of impulses.
\newblock Math. Comput. Simulation \textbf{34}(1), 23--49 (1992).
\newblock \doi{10.1016/0378-4754(92)90095-X}

\bibitem{motta2020}
Motta, M., Sartori, C.: Normality and nondegeneracy of the maximum principle in
  optimal impulsive control under state constraints.
\newblock J. Optim. Theory Appl. \textbf{185}(1), 44--71 (2020).
\newblock \doi{10.1007/s10957-020-01641-w}

\bibitem{neustadt1964}
Neustadt, L.W.: Optimization, a moment problem, and nonlinear programming.
\newblock J. Soc. Indust. Appl. Math. Ser. A Control \textbf{2}(1), 33--53
  (1964).
\newblock \doi{10.1137/0302004}

\bibitem{omelchenko-cnsns}
Omelchenko, A.: {Below-threshold bistability and implementation lag in a
  simplex model of radical vote-share dynamics}.
\newblock Commun. Nonlinear Sci. Numer. Simul. \textbf{162}(Part 3), 110392
  (2026).
\newblock \doi{10.1016/j.cnsns.2026.110392}

\bibitem{omelchenko-orf}
Omelchenko, A.: {Threshold-Safe Shock Absorption in a Compartmental Voter-Flow
  Model: A Conservative Impulse-Control Benchmark}.
\newblock Oper. Res. Forum \textbf{7}, 113 (2026).
\newblock \doi{10.1007/s43069-026-00702-6}

\bibitem{Rodrik1996}
Rodrik, D.: Understanding economic policy reform.
\newblock J. Econ. Lit. \textbf{34}(1), 9--41 (1996).
\newblock \urlprefix\url{https://www.jstor.org/stable/2729408}

\bibitem{Roland2002}
Roland, G.: The political economy of transition.
\newblock J. Econ. Perspect. \textbf{16}(1), 29--50 (2002).
\newblock \doi{10.1257/0895330027102}

\bibitem{shapiro2009}
Shapiro, A.: Semi-infinite programming, duality, discretization and optimality
  conditions.
\newblock Optimization \textbf{58}(2), 133--161 (2009).
\newblock \doi{10.1080/02331930902730070}

\bibitem{wolenski2007}
Wolenski, P.R., {\v{Z}}abi{\'c}, S.: A sampling method and approximation
  results for impulsive systems.
\newblock SIAM J. Control Optim. \textbf{46}(3), 983--998 (2007).
\newblock \doi{10.1137/040620734}

\end{thebibliography}
\end{document}